\documentclass[10pt,reqno]{amsart}

\usepackage{amsmath,amssymb,amsfonts,dsfont}
\usepackage{cite,color,graphicx,mathtools,hyperref}

\makeatletter
\newcommand{\smartsmall}{
  \ifdim \f@size pt > 10pt
    \small
  \fi
}
\makeatother

\newtheorem{theorem}{Theorem}
\newtheorem{corollary}{Corollary}
\newtheorem{remark}{Remark}

\renewcommand{\phi}{\varphi}
\newcommand{\cb}{\mathcal{B}}
\newcommand{\cf}{\mathcal{F}}
\newcommand{\chh}{\mathcal{H}}
\newcommand{\cj}{\mathcal{J}}
\newcommand{\ck}{\mathcal{K}}
\newcommand{\cl}{\mathcal{L}}
\newcommand{\cv}{\mathcal{V}}
\newcommand{\cz}{\mathcal{Z}}
\newcommand{\LPT}{{L_2(\mathds{T})}}
\newcommand{\LPTT}{{L_2(\mathds{T}^2)}}

\newcommand{\trans}{{\scriptscriptstyle \mathrm{T}}}
\newcommand{\tr}{\mathop{\rm tr}}

\newcommand{\matrixUT}{
  \left( \begin{array}{ccc}
    * & * & * \\
    0 & * & * \\
    0 & 0 & *
  \end{array} \right)
}
\newcommand{\matrixHT}{
  \left( \begin{array}{ccc}
    * & * & * \\
    * & * & * \\
    0 & * & *
  \end{array} \right)
}
\newcommand{\matrixSD}{
  \left( \begin{array}{ccc}
    0 & 0 & 0 \\
    * & 0 & 0 \\
    0 & * & 0
  \end{array} \right)
}

\newcommand{\tm}[1]{\textcolor{magenta}{#1}}
\newcommand{\tb}[1]{\textcolor{blue}{#1}}

\author{K.\,A. Rybakov}

\title[Orthogonal Expansion of Hadamard Fractional Brownian Motion]{Orthogonal Expansion of Hadamard Fractional Brownian Motion and Its Continuous-Time Simulation}

\begin{document}

\maketitle

\textbf{Abstract.} In this paper, we obtain a representation of Hadamard fractional Brownian motion as a series in Legendre polynomials. It forms the basis for the approximation and simulation of this random process in continuous time. In addition, a representation is proposed as a series in nonorthogonal polynomials whose coefficients are independent random variables having a standard normal distribution. Uniform convergence in mean square and with probability~1 is proved. Formulae for computing the approximation error and the results of numerical calculations are presented.

\vskip 0.5ex


\vskip 0.5ex


\makeatletter{\renewcommand*{\@makefnmark}{}
\footnotetext{Email: rkoffice@mail.ru}
}

\section{Introduction}\label{secIntro}

The study~\cite{BegCriPol_ADE26} introduces a new one-parameter family of Gaussian random processes, namely Hadamard fractional Brownian motion ($\mathcal{H}$-fBm), defined on the basis of the Hadamard fractional integration operator with a logarithmic kernel~\cite{KilSriTru_06}. The papers~\cite{BegCriPol_ADE26, BegGreMis_Ber26} establish fundamental properties of this random process, e.g., self-similarity, H\"{o}lder continuity of its sample paths, and the law of the iterated logarithm. $\mathcal{H}$-fBm is characterized by the parameter $\alpha > 0$: for $\alpha \in (0,1)$ it possesses the antipersistence property, while for $\alpha > 1$ it possesses long-range dependence. If $\alpha = 1$, then it coincides with standard Brownian motion (Bm).

The one-dimensional distribution of $\mathcal{H}$-fBm is identical to that of standard Bm, but the increments of the random process under consideration are generally nonstationary. Some of its properties agree with classical fractional Brownian motion (fBm)~\cite{ManNess_SR68}; however, in contrast to the latter, the Hurst index of $\mathcal{H}$-fBm does not depend on $\alpha$ and is equal to $1/2$. The listed properties open up opportunities for its application in financial mathematics or turbulence modeling.

Many approaches for simulating sample paths have been developed for classical fBm~\cite{DecUst_ESAIM99, Coe_JSS00, Die_MS02, DieMan_PEIS03, KijTam_13}; however, for $\mathcal{H}$-fBm, there is as yet no such variety of methods. Examples of sample paths for different $\alpha$ are given in~\cite{BegGreMis_Ber26}, but the details of the numerical experiment there are not described. It appears that they were obtained using numerical integration based on a preliminarily simulated sample path of standard Bm (in discrete time).

In addition to numerical integration, we can apply a simulation method suitable for any Gaussian random process. It reduces to simulating a centered Gaussian vector of increments from the covariance matrix~\cite{Law_21}, which, in turn, is determined by the covariance function of $\mathcal{H}$-fBm (taking into account that its mathematical expectation is zero). However, the difficulty is that the covariance function of the random process under consideration is not elementary. This circumstance complicates expanding the random process in eigenfunctions of the corresponding covariance operator.

This study proposes using a representation of $\mathcal{H}$-fBm as a series in Legendre polynomials based on the integral representation from~\cite{BegCriPol_ADE26, BegGreMis_Ber26}. The corresponding kernel can be expanded in a series using Legendre polynomials. The expansion coefficients are determined exactly; explicit and recurrence relations have been obtained for them. The partial sum of the series makes it possible to approximate $\mathcal{H}$-fBm, e.g., for its approximate simulation in continuous time, and the mean-square approximation error is computed exactly. The proposed approach is based on the ideas from~\cite{Ryb_Comp25, Ryb_MCAP25} and also uses, in particular, the notation system adopted therein.

In addition to the introduction, the paper includes several sections. Section~\ref{secHFBM} presents the definition of $\mathcal{H}$-fBm and formulates the problem statement. Section~\ref{secPreliminary} gives the theorem on the representation of $\mathcal{H}$-fBm as a series in Legendre polynomials, as well as some auxiliary results obtained earlier but necessary in this study. Section~\ref{secMain} contains the main results of the work: explicit and recurrence relations for the expansion coefficients of the kernel corresponding to the integral representation of $\mathcal{H}$-fBm, as well as a convergence theorem and a corollary from it. Section~\ref{secSpHFBM} presents results related to the approximation of $\mathcal{H}$-fBm and its covariance function, and also gives numerical results and plots. Section~\ref{secSpConcl} provides concluding remarks.

\section{Problem Statement}\label{secHFBM}

$\mathcal{H}$-fBm with parameter $\alpha > 0$, defined on a complete probability space $(\Omega,\cf,\mathrm{P})$, is a random process that is represented as the stochastic integral~\cite{BegGreMis_Ber26}:
\begin{equation}\label{eqDefHFBMFinite}
  B_\alpha^\chh(t) = \int_0^t k_\alpha^\chh(t,\tau) dB(\tau), \ \ \ t \geqslant 0,
\end{equation}
where
\[
  k_\alpha^\chh(t,\tau) = \frac{1}{\sqrt{\Gamma(\alpha)}} \biggl( \log \frac{t}{\tau} \biggr)^{\frac{\alpha-1}{2}} 1(t-\tau)
\]
and $B(\cdot)$ is standard Bm. In the last expression, $\Gamma(\cdot)$ is the Gamma function and $1(\cdot)$ is the Heaviside function, i.e., the indicator of the set $(0,+\infty)$. For $\alpha = 1$, we obtain $k_\alpha^\chh(t,\tau) = 1(t-\tau)$, hence $B(t) = B_1^\chh(t)$, i.e., standard Bm can be regarded as a special case of $\mathcal{H}$-fBm.

The random process $B_\alpha^\chh(\cdot)$ is Gaussian with zero mathematical expectation and covariance function
\[
  R_\alpha^\chh(t,\tau) = \left\{
    \begin{aligned}
      & t & & \text{for} ~ t = \tau, \\
      & \frac{2^{1-\alpha} \sqrt{\pi}}{\Gamma(\alpha/2)} \, \Psi \biggl( \frac{1-\alpha}{2}, 1-\alpha, \log \frac{\max\{t,\tau\}}{\min\{t,\tau\}} \biggr) \min\{t,\tau\} & & \text{for} ~ t \neq \tau,
    \end{aligned}
  \right.
\]
where $\Psi(\cdot)$ is Tricomi's confluent hypergeometric function (the confluent hypergeometric function of the second kind~\cite{AbrSte_72}); $t,\tau > 0$ (for $t = 0$ or $\tau = 0$, the function is extended by continuity to zero). The variances of the random processes $B_\alpha^\chh(\cdot)$ and $B(\cdot)$ are identical.

Next, we consider the problem of representing and simulating $\mathcal{H}$-fBm on the interval $\mathds{T} = [0,T]$ using an orthogonal expansion. The approach used here is based on the matrix representation of the integral operator defined on the space $\LPT$ of square-integrable functions on $\mathds{T}$:
\begin{equation}\label{eqLinearIO}
  \ck_\alpha^\chh \phi(t) = \int_0^t k_\alpha^\chh(t,\tau) \phi(\tau) d\tau, \ \ \ \phi(\cdot) \in \LPT.
\end{equation}

It is easy to show that $\ck_\alpha^\chh$ is a Hilbert--Schmidt operator~\cite{KolFom_76}. Indeed, we can find the integral
\[
  I = \int_{\mathds{T}^2} \bigl( k_\alpha^\chh(t,\tau) \bigr)^2 dt d\tau = \frac{1}{\Gamma(\alpha)} \int_0^T \biggl[ \, \int_0^t \biggl( \log \frac{t}{\tau} \biggr)^{\alpha-1} d\tau \biggr] dt,
\]
using the substitution
\begin{equation}\label{eqReplacing}
  s = \log \frac{t}{\tau}, \ \ \ \tau = t \, \mathrm{e}^{-s}, \ \ \ d\tau = -t \, \mathrm{e}^{-s} ds.
\end{equation}
Then
\begin{equation}\label{eqKalphaSquaredNorm}
  I = \frac{1}{\Gamma(\alpha)} \int_0^T t \biggl[ \, \underbrace{\int_0^{+\infty} s^{\alpha-1} \mathrm{e}^{-s} ds}_{\Gamma(\alpha)} \, \biggr] dt = \int_0^T t dt = \frac{T^2}{2},
\end{equation}
hence $k_\alpha^\chh(\cdot) \in \LPTT$ and $\| k_\alpha^\chh(\cdot) \|_\LPTT^2 = I$, where $\LPTT$ is the space of square-integrable functions on the set $\mathds{T}^2$.

The use of the matrix representation of the integral operator presupposes computing the expansion coefficients of the function $k_\alpha^\chh(\cdot)$, or the kernel of the operator $\ck_\alpha^\chh$, with respect to an orthonormal basis of $\LPTT$. In such problems, one chooses an orthonormal basis of $\LPT$ and forms an orthonormal basis of $\LPTT = \LPT \otimes \LPT$. As such a basis, Legendre polynomials are utilized below~\cite{SolSemPeshNed_79}:
\begin{equation}\label{eqDefLeg}
  \hat P(i,t) = \sqrt{\frac{2i+1}{T}} \, P(i,t), \ \ \ i = 0,1,2,\dots,
\end{equation}
where
\begin{equation}\label{eqDefLegUnnormed}
  P(i,t) = \sum\limits_{k = 0}^i {l_{ik} \, \frac{t^k}{T^k}},
\end{equation}
and the coefficients $l_{ik}$ are specified in the form
\begin{equation}\label{eqDefLegCoef}
  l_{ik} = (-1)^{i-k} C^i_{i+k} C^{i-k}_i = \left\{
    \begin{aligned}
      & (-1)^i & & \text{for} ~ k = 0, \\
      & (-1)^{i-k} \prod\limits_{m=1}^k \frac{(i-m+1)(i+m)}{m^2} & & \text{for} ~ k > 0.
    \end{aligned}
  \right.
\end{equation}

Thus, it is required to find the values
\begin{equation}\label{eqSpKH}
  K_{ij}^\alpha = \int_{\mathds{T}^2} \hat P(i,t) \hat P(j,\tau) k_\alpha^\chh(t,\tau) dt d\tau = \int_\mathds{T} \hat P(i,t) \biggl[ \, \int_0^t k_\alpha^\chh(t,\tau) \hat P(j,\tau) d\tau \biggr] dt, \ \ \ i,j = 0,1,2,\dots
\end{equation}

The choice of Legendre polynomials is primarily motivated by the fact that a polynomial basis allows one to obtain analytical expressions for $K_{ij}^\alpha$ (explicit or recurrence). For the same reason, Legendre polynomials were used earlier for the representation of classical fBm~\cite{Ryb_Comp25, Ryb_MCAP25}.

The solution of the stated problem makes it possible to obtain both exact and approximate representations of $\mathcal{H}$-fBm. In the first case, we deal with its representation as a series in Legendre polynomials, i.e., as an orthogonal expansion (the expansion coefficients are correlated Gaussian random variables). In addition, a representation is obtained as a series in nonorthogonal polynomials with coefficients that are independent random variables having a standard normal distribution. In the second case, it is proposed to use a partial sum of the series, representing $\mathcal{H}$-fBm approximately as a polynomial with random coefficients. Both variants define the random process under consideration in continuous time. Moreover, for the second variant, we can compute the mean-square approximation error exactly.

\begin{remark}\label{remControl}
Using the terminology adopted in signal processing and control theory, formula~\eqref{eqDefHFBMFinite} defines a shaping filter for a signal with given moment characteristics~\cite{SolSemPeshNed_79}. This formula defines a linear dynamical system that transforms standard Gaussian white noise into the random process $B_\alpha^\chh(\cdot)$. In this context, $k_\alpha^\chh(\cdot)$ is called the impulse response function, and the values $K_{ij}^\alpha$ form a two-dimensional nonstationary transfer function (or the spectral characteristic $K^\alpha$ in the terminology from~\cite{BagMikPanRyb_Springer20}).
\end{remark}

\section{Preliminary Results}\label{secPreliminary}

The main results presented in this paper are based on the following statement.

\begin{theorem}\label{thmPreliminary}
Let $K^\alpha$ be an infinite matrix with entries $K_{ij}^\alpha$ defined by equation~\eqref{eqSpKH}, $\alpha > 0$. In addition, let
\begin{equation}\label{eqSpCV}
  \cv_i = \int_\mathds{T} {\hat P(i,t) dB(t)}, \ \ \ i = 0,1,2,\dots,
\end{equation}
i.e., the random variables $\cv_i$ are independent and have a standard normal distribution: $\mathrm{E} \cv_i = 0$ and $\mathrm{E} \cv_i^2 = 1$, where $\mathrm{E}$ denotes mathematical expectation.

Then $\mathcal{H}$-fBm is represented as a series in Legendre polynomials~\eqref{eqDefLeg}:
\begin{equation}\label{eqSpHFBMFinite}
  B_\alpha^\chh(t) = \sum\limits_{i = 0}^\infty \cb_i^\alpha \hat P(i,t), \ \ \ t \in \mathds{T},
\end{equation}
where
\begin{equation}\label{eqSpHFBMCoef}
  \cb_i^\alpha = \sum\limits_{j = 0}^\infty K_{ij}^\alpha \cv_j, \ \ \ i = 0,1,2,\dots
\end{equation}
\end{theorem}

The proof uses only the fact that the function $k_\alpha^\chh(\cdot)$ belongs to $\LPTT$. It is similar to the proof of the theorem on the representation of classical fBm as an expansion in an arbitrary orthonormal basis of $\LPT$~\cite{Ryb_Comp25}.

\begin{remark}\label{remConvergence}
We can regard representation~\eqref{eqSpHFBMFinite} of the random process $B_\alpha^\chh(t) = B_\alpha^\chh(t,\omega)$, $\omega \in \Omega$, as an orthogonal expansion in the space $\LPT \otimes \cl_2$, where $\cl_2 = L_2(\Omega)$ is the Hilbert space of random variables~\cite{GihSco_77}, i.e.,
\begin{equation}\label{eqSpHFBMFiniteFull}
  B_\alpha^\chh(\cdot) = \sum\limits_{i,j = 0}^\infty K_{ij}^\alpha \hat P(i,\cdot) \cv_j,
\end{equation}
with respect to the orthonormal basis formed by all possible products of the functions $\hat P(i,\cdot)$ and the random variables $\cv_j = \cv_j(\omega)$. Here, we take into account that the random variables $\cv_j$ form an orthonormal basis of the subspace
\[
  \cl'_2 = \biggl\{ \int_\mathds{T} \phi(t) dB(t) \colon \phi(\cdot) \in \LPT \biggr\} \subset \cl_2.
\]

The convergence of the series is understood in the mean-square sense (these are summable series); therefore, it does not depend on the order of summation, and formula~\eqref{eqSpHFBMFinite} is a special case of~\eqref{eqSpHFBMFiniteFull}.
\end{remark}

For representation~\eqref{eqSpHFBMFinite} to be constructive, it is necessary to find analytical expressions for $K_{ij}^\alpha$. Here, we need the explicit formula for computing the expansion coefficients of the power function $f_\mu(t) = t^\mu$, $\mu > -1/2$, in Legendre polynomials~\eqref{eqDefLeg}, obtained in~\cite{Ryb_Comp25}:
\[
  F_i^\mu = \int_\mathds{T} {t^\mu \hat P(i,t) dt} = \sqrt{\frac{2i+1}{T}} \sum\limits_{k = 0}^i {l_{ik} \, \frac{T^{\mu+1}}{\mu+k+1}} = T^\mu \sqrt{T} \, \frac{\sqrt{2i+1} \, \mu^{\underline{i}}}{(\mu+1)^{\overline{i+1}}}, \ \ \ i = 0,1,2,\dots,
\]
where $\mu^{\underline{i}}$ and $(\mu+1)^{\overline{i+1}}$ are the falling and rising factorials, respectively:
\[
  \mu^{\underline{i}} = \mu (\mu-1) \ldots (\mu-i+1) \ \ \ \text{and} \ \ \ \mu^{\overline{i}} = \mu (\mu+1) \ldots (\mu+i-1) \ \ \ (\mu^{\underline{0}} = \mu^{\overline{0}} = 1),
\]
from which follows the recurrence relation
\[
  F_0^\mu = \frac{T^\mu \sqrt{T}}{\mu+1}, \ \ \ F_i^\mu = \sqrt{\frac{2i+1}{2i-1}} \, \frac{\mu-i+1}{\mu+i+1} \, F_{i-1}^\mu, \ \ \ i = 1,2,\dots
\]

However, in this paper it suffices to use the values $\mu = k \in \{0,1,2,\dots\}$. Then
\begin{equation}\label{eqSpFkExplicit}
  F_i^k = T^k \sqrt{T} \, \frac{\sqrt{2i+1} \, k^{\underline{i}}}{(k+1)^{\overline{i+1}}}, \ \ \ i = 0,1,\dots,k,
\end{equation}
and the remaining values $F_i^k$ for $i > k$ are zero, since $k^{\underline{i}} = 0$. The recurrence relation for the nonzero values $F_i^k$ has the form
\begin{equation}\label{eqSpFkImplicit}
  F_0^k = \frac{T^k \sqrt{T}}{k+1}, \ \ \ F_i^k = \sqrt{\frac{2i+1}{2i-1}} \, \frac{k-i+1}{k+i+1} \, F_{i-1}^k, \ \ \ i = 1,2,\dots,k.
\end{equation}

\section{Main Results}\label{secMain}

This section presents the solution of the problem formulated in Section~\ref{secHFBM}. Below, explicit formulae for the entries of the matrix $K^\alpha$ are given.

\begin{theorem}\label{thmMain1}
Let $K^\alpha$ be an infinite matrix with entries $K_{ij}^\alpha$ defined by equation~\eqref{eqSpKH}, $\alpha > 0$. Then, the following expression holds for its column with index $j$:
\begin{equation}\label{eqSpOperKHLExplicit}
  K_{*j}^\alpha = \frac{2^{1-\alpha} \sqrt{\pi \Gamma(\alpha)}}{\Gamma(\alpha/2)} \sqrt{\frac{2j+1}{T}} \sum\limits_{k = 0}^j \frac{l_{jk}}{T^k (k+1)^{(\alpha+1)/2}} \, F^{k+1}, \ \ \ j = 0,1,2,\dots,
\end{equation}
where the entries of the infinite column matrix $F^{k+1}$ are given by~\eqref{eqSpFkExplicit} and~\eqref{eqSpFkImplicit}.
\end{theorem}

\begin{proof}
Taking into account relation~\eqref{eqLinearIO}, equation~\eqref{eqSpKH} for the expansion coefficients $K_{ij}^\alpha$ can be written as follows:
\[
  K_{ij}^\alpha = \int_\mathds{T} \hat P(i,t) \ck_\alpha^\chh \hat P(j,t) dt = \sqrt{\frac{2j+1}{T}} \int_\mathds{T} {\hat P(i,t) \sum\limits_{k = 0}^j {l_{jk} \, \frac{\ck_\alpha^\chh t^k}{T^k}} \, dt}, \ \ \ i,j = 0,1,2,\dots,
\]
where the operator $\ck_\alpha^\chh$ is defined by~\eqref{eqLinearIO}.

Using the substitution~\eqref{eqReplacing}, we find
\[
  \ck_\alpha^\chh t^k = \frac{1}{\sqrt{\Gamma(\alpha)}} \int_0^t \biggl( \log \frac{t}{\tau} \biggr)^{\frac{\alpha-1}{2}} \tau^k d\tau = \frac{1}{\sqrt{\Gamma(\alpha)}} \, t^{k+1} \int_0^{+\infty} s^{\frac{\alpha-1}{2}} \mathrm{e}^{-(k+1)s} ds.
\]

Making the additional substitution $x = (k+1)s$ (so that $s = x/(k+1)$ and $ds = dx/(k+1)$), we have
\begin{align*}
  \ck_\alpha^\chh t^k & = \frac{1}{\sqrt{\Gamma(\alpha)}} \, \frac{t^{k+1}}{(k+1)^{(\alpha+1)/2}} \int_0^{+\infty} {x^\frac{\alpha-1}{2} \mathrm{e}^{-x} dx} \\
  & = \frac{1}{\sqrt{\Gamma(\alpha)}} \, \frac{t^{k+1}}{(k+1)^{(\alpha+1)/2}} \underbrace{\int_0^{+\infty} x^{\frac{\alpha+1}{2}-1} \mathrm{e}^{-x} dx}_{\Gamma((\alpha+1)/2)} = \frac{\Gamma((\alpha+1)/2)}{\sqrt{\Gamma(\alpha)}} \, \frac{t^{k+1}}{(k+1)^{(\alpha+1)/2}};
\end{align*}
consequently,
\[
  K_{ij}^\alpha = \frac{\Gamma((\alpha+1)/2)}{\sqrt{\Gamma(\alpha)}} \sqrt{\frac{2j+1}{T}} \int_\mathds{T} {\hat P(i,t) \sum\limits_{k = 0}^j {l_{jk} \, \frac{t^{k+1}}{T^k (k+1)^{(\alpha+1)/2}}} \, dt},
\]
or
\[
  K_{ij}^\alpha = \frac{\Gamma((\alpha+1)/2)}{\sqrt{\Gamma(\alpha)}} \sqrt{\frac{2j+1}{T}} \sum\limits_{k = 0}^j {l_{jk} \, \frac{F_i^{k+1}}{T^k (k+1)^{(\alpha+1)/2}}},
\]
where $F_i^{k+1}$ are the expansion coefficients of the power function $f_{k+1}(t) = t^{k+1}$ in Legendre polynomials~\eqref{eqDefLeg}.

Next, we use the duplication formula for the Gamma function (Legendre's formula)~\cite{AbrSte_72}:
\[
  \Gamma(z) \, \Gamma \biggl( z + \frac{1}{2} \biggr) = 2^{1-2z} \sqrt{\pi} \, \Gamma(2z).
\]
Then
\[
  \Gamma \biggl( \frac{\alpha}{2} \biggr) \Gamma \biggl( \frac{\alpha+1}{2} \biggr) = 2^{1-\alpha} \sqrt{\pi} \, \Gamma(\alpha)
\]
and
\[
  K_{ij}^\alpha = \frac{2^{1-\alpha} \sqrt{\pi \Gamma(\alpha)}}{\Gamma(\alpha/2)} \sqrt{\frac{2j+1}{T}} \sum\limits_{k = 0}^j {l_{jk} \, \frac{F_i^{k+1}}{T^k (k+1)^{(\alpha+1)/2}}}.
\]

Using vector notation, we obtain~\eqref{eqSpOperKHLExplicit}. The theorem is proved.
\end{proof}

Consider some properties of the matrix $K^\alpha$. The entries of the column matrix $F^k$ are zero starting from index $k+1$ (indexing starts from zero), since the expansion of the function $f_k(t) = t^k$ in Legendre polynomials includes only the functions $\hat P(i,\cdot)$ with indices $i = 0,1,\dots,k$. Consequently, $K^\alpha$ is an upper Hessenberg matrix (an almost upper triangular matrix). This property allows one to write formula~\eqref{eqSpHFBMCoef} in the form
\begin{equation}\label{eqSpHFBMCoefFinite}
  \cb_i^\alpha = \sum\limits_{j = \max\{0,i-1\}}^\infty K_{ij}^\alpha \cv_j, \ \ \ i = 0,1,2,\dots
\end{equation}

The matrix $K^\alpha$ is represented as the product of three matrices: the first and third are upper triangular, and the second is subdiagonal (only this matrix depends on $\alpha$):
\begin{equation}\label{eqSpHFBM1}
  K^\alpha = A J^\alpha B,
\end{equation}
where the products $A J^\alpha$ and $J^\alpha B$ are also upper Hessenberg matrices. For clarity, the structure of the matrices can be illustrated by the formula
\[
  \matrixHT = \mathrlap{\underbrace{\phantom{\matrixUT \matrixSD}}_{\scriptsize \matrixHT}} \matrixUT \overbrace{\matrixSD \matrixUT}^{\scriptsize \matrixHT},
\]
where $*$ denotes (in general) a nonzero entry.

Representation~\eqref{eqSpHFBM1} has the following explanation. The matrix $J^\alpha$ is the matrix representation of the operator $\ck_\alpha^\chh$ with respect to the functions $\{ f_k(\cdot) \}_{k=0}^\infty$, which form a nonorthogonal basis of $\LPT$ (the Legendre polynomials~\eqref{eqDefLeg} are obtained by orthogonalizing this system of functions on $\mathds{T}$ with subsequent normalization). Furthermore, $A$ and $B$ are transition matrices relating the nonorthogonal and orthonormal bases $\{ f_k(\cdot) \}_{k=0}^\infty$ and $\{ \hat P(i,\cdot) \}_{i=0}^\infty$: the matrix $A$ is formed by the expansion coefficients of the functions $f_k(\cdot)$ in Legendre polynomials, and the matrix $B$ contains the coefficients of the Legendre polynomials. Consequently, the matrices $A$ and $B$ are mutually inverse:
\[
  A B = B A = E,
\]
where $E$ is the infinite identity matrix, and $K^\alpha$ and $J^\alpha$ are similar matrices.

Below, expressions are given for the nonzero entries of these matrices only:
\[
  A_{ij} = T^j \sqrt{T} \, \frac{\sqrt{2i+1} \, j^{\underline{i}}}{(j+1)^{\overline{i+1}}}, \ \ \
  J_{j+1,j}^\alpha = \frac{2^{1-\alpha} \sqrt{\pi \Gamma(\alpha)}}{\Gamma(\alpha/2)} \, \frac{1}{(j+1)^{(\alpha+1)/2}}, \ \ \
  B_{ij} = \sqrt{\frac{2j+1}{T}} \, \frac{l_{ji}}{T^i},
\]
where $j = 0,1,2,\dots$ and $i = 0,1,\dots,j$, or in the form of recurrence relations
\begin{align}
  A_{0j} & = T^j \sqrt{T} \, \frac{1}{j+1}, & A_{ij} & = \sqrt{\frac{2i+1}{2i-1}} \, \frac{j - i + 1}{j + i + 1} \, A_{i-1,j}; \label{eqSpA} \\
  B_{0j} & = (-1)^j \, \sqrt{\frac{2j+1}{T}}, & B_{ij} & = -\frac{(j - i + 1)(j + i)}{i^2 T} \, B_{i-1,j}, \label{eqSpB}
\end{align}
where $j = 0,1,2,\dots$ and $i = 1,2,\dots,j$.

Representation~\eqref{eqSpHFBM1} is convenient because the matrices $A$ and $B$ do not depend on $\alpha$, while the matrix $J^\alpha$, which depends on $\alpha$, has a very simple structure. Since $J^\alpha$ is a subdiagonal matrix, multiplying an arbitrary matrix by $J^\alpha$ on the right leads to a left shift and scaling of its columns, where the column with index $j = 0$ is discarded. Multiplying an arbitrary matrix by $J^\alpha$ on the left leads to a downward shift and scaling of its rows, where a zero row with index $i = 0$ is added. As a result,
\begin{equation}\label{eqSpHFBM2a}
  K^\alpha = A^\alpha B \ \ \ (A^\alpha = A J^\alpha),
\end{equation}
where
\[
  A_{ij}^\alpha = T^{j+1} \sqrt{T} \, \frac{2^{1-\alpha} \sqrt{\pi \Gamma(\alpha)}}{\Gamma(\alpha/2)} \, \frac{\sqrt{2i+1} \, (j+1)^{\underline{i}}}{(j+1)^{(\alpha+1)/2} (j+2)^{\overline{i+1}}}, \ \ \ j = 0,1,2,\dots, \ \ \ i = 0,1,\dots,j+1,
\]
or
\begin{equation}\label{eqSpHFBM2b}
  K^\alpha = A B^\alpha \ \ \ (B^\alpha = J^\alpha B),
\end{equation}
where
\[
  B_{0j}^\alpha = 0, \ \ \ B_{ij}^\alpha = \frac{2^{1-\alpha} \sqrt{\pi \Gamma(\alpha)}}{\Gamma(\alpha/2)} \sqrt{\frac{2j+1}{T}} \, \frac{l_{j,i-1}}{T^{i-1} i^{(\alpha+1)/2}}, \ \ \ j = 0,1,2,\dots, \ \ \ i = 1,2,\dots,j+1.
\]

The corresponding recurrence relations have the form
\begin{equation}\label{eqSpAalpha}
  \begin{aligned}
    A_{0j}^\alpha & = T^{j+1} \sqrt{T} \, \frac{2^{1-\alpha} \sqrt{\pi \Gamma(\alpha)}}{\Gamma(\alpha/2)} \, \frac{1}{(j+1)^{(\alpha+1)/2} (j+2)}, \\
    A_{ij}^\alpha & = \sqrt{\frac{2i+1}{2i-1}} \, \frac{j - i + 2}{j + i + 2} \, A_{i-1,j}^\alpha, \ \ \ i = 1,2,\dots,j+1;
  \end{aligned}
\end{equation}
\begin{equation}\label{eqSpBalpha}
  \begin{aligned}
    B_{0j}^\alpha & = 0, \ \ \ B_{1j}^\alpha = (-1)^j \, \frac{2^{1-\alpha} \sqrt{\pi \Gamma(\alpha)}}{\Gamma(\alpha/2)} \sqrt{\frac{2j+1}{T}}, \\
    B_{ij}^\alpha & = -\biggl( \frac{i-1}{i} \biggr)^{(\alpha+1)/2} \frac{(j - i + 2)(j + i - 1)}{(i-1)^2 T} \, B_{i-1,j}^\alpha, \ \ \ i = 2,3,\dots,j+1,
  \end{aligned}
\end{equation}
where $j = 0,1,2,\dots$

\begin{remark}\label{remHFBM1}
Consider two special cases: $\alpha = 1$ and $\alpha = 3$. If $\alpha = 1$, then the nonzero entries of the matrix $K^\alpha$ satisfy the relations
\[
  K_{00}^\alpha = \frac{T}{2}, \ \ \ K_{i,i-1}^\alpha = -K_{i-1,i}^\alpha = \frac{T}{2\sqrt{4i^2-1}}, \ \ \ i = 1,2,\dots
\]

This is a well-known result~\cite{SolSemPeshNed_79}, since the operator $\ck_\alpha^\chh$ is the integration operator for $\alpha = 1$, and the entries of the matrix $K^\alpha$ are the expansion coefficients of the function $k_\alpha^\chh(t,\tau) = 1(t-\tau)$. Usually this operator is denoted by $\cj$, and $P^{-1}$ is used to denote the corresponding matrix.

The paper~\cite{BegGreMis_Ber26} notes that the case $\alpha \geqslant 3$ is not very interesting from the point of view of applications; however, if $\alpha = 3$, then the matrix $K^\alpha$ possesses properties that are useful to mention:
\begin{equation}\label{eqSpOperKHSymm}
  K_{ij}^\alpha = K_{ji}^\alpha, \ \ \ i,j = 1,2,\dots,
\end{equation}
and
\begin{equation}\label{eqSpOperKHZero}
  K_{ij}^\alpha = 0, \ \ \ j = 3,4,\dots, \ \ \ i = 1,\dots,j-2.
\end{equation}

Indeed, on the one hand, for $i,j = 1,2,\dots$, we have the equality
\begin{gather*}
  \int_{\mathds{T}^2} \hat P(i,t) \log \frac{t}{\tau} \, \hat P(j,\tau) dt d\tau = \int_{\mathds{T}^2} \hat P(i,t) \log t \, \hat P(j,\tau) dt d\tau - \int_{\mathds{T}^2} \hat P(i,t) \log \tau \, \hat P(j,\tau) dt d\tau \\
  = \int_\mathds{T} \hat P(i,t) \log t \, dt \int_\mathds{T} \hat P(j,\tau) d\tau - \int_\mathds{T} \hat P(i,t) dt \int_\mathds{T} \log \tau \, \hat P(j,\tau) d\tau = 0,
\end{gather*}
since
\[
  \int_\mathds{T} \hat P(i,t) dt = \int_\mathds{T} \hat P(j,\tau) d\tau = 0,
\]
which follows from the orthogonality of the Legendre polynomials~\eqref{eqDefLeg} (the functions $\hat P(0,t) = \mathrm{const}$ and $\hat P(i,t)$ for $i = 1,2,\dots$ are orthogonal).

On the other hand,
\begin{gather*}
  \int_{\mathds{T}^2} \hat P(i,t) \log \frac{t}{\tau} \, \hat P(j,\tau) dt d\tau = \int_\mathds{T} \hat P(i,t) \biggl[ \int_\mathds{T} \log \frac{t}{\tau} \, \hat P(j,\tau) \bigl( 1(t-\tau) + 1(\tau - t) \bigr) d\tau \biggr] dt \\
  = \int_\mathds{T} \hat P(i,t) \biggl[ \int_0^t \log \frac{t}{\tau} \, \hat P(j,\tau) d\tau \biggr] dt - \int_\mathds{T} \hat P(i,t) \biggl[ \int_t^T \log \frac{\tau}{t} \, \hat P(j,\tau) d\tau \biggr] dt.
\end{gather*}

Consequently,
\[
  \int_\mathds{T} \hat P(i,t) \biggl[ \int_0^t k_\alpha^\chh(t,\tau) \hat P(j,\tau) d\tau \biggr] dt = \int_\mathds{T} \hat P(i,t) \biggl[ \int_t^T k_\alpha^\chh(\tau,t) \hat P(j,\tau) d\tau \biggr] dt,
\]
i.e., property~\eqref{eqSpOperKHSymm} holds, since interchanging the arguments of the function $k_\alpha^\chh(\cdot)$ ($k_\alpha^\chh(t,\tau) \mapsto k_\alpha^\chh(\tau,t)$) corresponds, for the matrix representation, to transposition ($K^\alpha \mapsto (K^\alpha)^\trans$, i.e., passing to the adjoint operator). This property holds not only when Legendre polynomials are chosen as a basis of $\LPT$, but also for any other basis containing a constant function, which usually has index zero. For example, it holds for trigonometric functions, Walsh functions, and Haar functions~\cite{SolSemPeshNed_79}.

Property~\eqref{eqSpOperKHZero} follows from the fact that $K^\alpha$ is an upper Hessenberg matrix for any $\alpha > 0$, and from property~\eqref{eqSpOperKHSymm}. Thus, $K^\alpha$ is an almost symmetric tridiagonal matrix for $\alpha = 3$ (the indicated property is violated only for the row with index $i = 0$ and the column with index $j = 0$).
\end{remark}

Formula~\eqref{eqSpFkExplicit} implies that all expansion coefficients $F_i^{k+1}$ contain the factor $T^{k+3/2}$; therefore, all expansion coefficients $K_{ij}^\alpha$ include the factor $T$, and the values $K_{ij}^\alpha / T$ do not depend on $T$. Consequently, it suffices to find the matrix representation of the operator $\ck_\alpha^\chh$ for $\mathds{T} = [0,1]$; then the matrix representation for $\mathds{T} = [0,T]$ can be obtained using the scaling factor $T$ (the same as for the matrix representation of the integration operator $\cj$, see Remark~\ref{remHFBM1}).

This corresponds to the self-similarity property of $\mathcal{H}$-fBm, namely, $B_\alpha^\chh(\cdot)$ is a self-similar random process with Hurst index $H = 1/2$ (the same as for standard Bm)~\cite{BegGreMis_Ber26}.

The factor $1/\sqrt{T}$ in all functions $\hat P(i,\cdot)$ (see formula~\eqref{eqDefLeg}) ensures the presence of a common factor $T^{1/2}$ on the right-hand side of representation~\eqref{eqSpHFBMFinite}. Thus,
\[
  \mathrm{Law} \bigl( B_\alpha^\chh(ct), t \geqslant 0 \bigr) = \mathrm{Law} \bigl( \sqrt{c} B_\alpha^\chh(t), t \geqslant 0 \bigr), \ \ \ c > 0,
\]
where $\mathrm{Law}(\cdot)$ denotes the distribution law~\cite{Shi_99}.

From the computational point of view, finding the matrix $K^\alpha$ for $\mathds{T} = [0,1]$ is preferable, since it requires fewer arithmetic and algebraic operations. The following statement, which takes into account the self-similarity property, contains explicit and recurrence relations for $K_{ij}^\alpha$.

\begin{theorem}\label{thmMain2}
Let $K^\alpha$ be an infinite matrix with entries $K_{ij}^\alpha$ defined by equation~\eqref{eqSpKH}, $\alpha > 0$. Then, the following expression holds for the nonzero entries of the matrix $K^\alpha$:
\begin{equation}\label{eqSpOperKHLSum}
  \begin{gathered}
    K_{ij}^\alpha = T \sqrt{(2i+1)(2j+1)} \sum_{k = \max\{0,i-1\}}^j a_{ik}^\alpha b_{kj}, \\
    j = 0,1,2,\dots, \ \ \ i = 0,1,\dots,j+1,
  \end{gathered}
\end{equation}
where $a_{ij}^\alpha$ and $b_{ij}$ satisfy the following recurrence relations:
\begin{gather}
  \begin{gathered}
    a_{0j}^\alpha = \frac{2^{1-\alpha} \sqrt{\pi \Gamma(\alpha)}}{\Gamma(\alpha/2)} \, \frac{1}{(j+1)^{(\alpha+1)/2} (j+2)}, \ \ \ a_{ij}^\alpha = \frac{j - i + 2}{j + i + 2} \, a_{i-1,j}^\alpha, \\
    j = 0,1,2,\dots, \ \ \ i = 1,2,\dots,j+1;
  \end{gathered} \label{eqSpaalpha} \\
  \begin{gathered}
    b_{0j} = (-1)^j, \ \ \ b_{ij} = -\frac{(j - i + 1)(j + i)}{i^2} \, b_{i-1,j}, \\
    j = 0,1,2,\dots, \ \ \ i = 1,2,\dots,j.
  \end{gathered} \label{eqSpb}
\end{gather}
\end{theorem}

\begin{proof}
Recall that the matrix $A$ is formed by the expansion coefficients of the functions $f_k(t) = t^k$ in Legendre polynomials~\eqref{eqDefLeg}, and $A^\alpha = A J^\alpha$. To find the entries of the matrix $A$, we can use the expansion coefficients of the functions $f_k(\cdot)$ in unnormalized Legendre polynomials~\eqref{eqDefLegUnnormed}, taking the normalizing coefficient into account later. Then, setting $T = 1$, based on formula~\eqref{eqSpAalpha} we obtain
\[
  A_{ij}^\alpha = \sqrt{2i+1} \, a_{ij}^\alpha, \ \ \ j = 0,1,2,\dots, \ \ \ i = 0,1,\dots,j+1,
\]
where $a_{ij}^\alpha$ are determined by recurrence relation~\eqref{eqSpaalpha}.

The matrix $B$ contains the coefficients of the Legendre polynomials. Similarly, setting $T = 1$ and using the unnormalized Legendre polynomials, we find
\[
  B_{ij} = \sqrt{2j+1} \, b_{ij}, \ \ \ j = 0,1,2,\dots, \ \ \ i = 0,1,\dots,j,
\]
where $b_{ij}$ satisfy recurrence relation~\eqref{eqSpb}.

Above, only the nonzero entries of the matrices are given. Then, for $T = 1$, taking into account that $K^\alpha$ is an upper Hessenberg matrix, equation~\eqref{eqSpHFBM2a} yields
\begin{gather*}
  K_{ij}^\alpha = \sum_{k = 0}^\infty A_{ik}^\alpha B_{kj} = \sum_{k = \max\{0,i-1\}}^j A_{ik}^\alpha B_{kj} = \sqrt{(2i+1)(2j+1)} \sum_{k = \max\{0,i-1\}}^j a_{ik}^\alpha b_{kj}, \\
  j = 0,1,2,\dots, \ \ \ i = 0,1,\dots,j+1,
\end{gather*}
and the remaining entries of the matrix $K^\alpha$ are zero.

Taking into account the self-similarity property of $\mathcal{H}$-fBm with Hurst index $H = 1/2$, for arbitrary $T > 0$ we obtain formula~\eqref{eqSpOperKHLSum}. The theorem is proved.
\end{proof}

\begin{remark}\label{remHFBM2}
Compared with Theorem~\ref{thmMain1}, Theorem~\ref{thmMain2} allows one to construct a less computationally demanding algorithm for computing the entries of the matrix $K^\alpha$. A similar result can be proposed on the basis of~\eqref{eqSpHFBM2b}; however, it is shown below that the use of equation~\eqref{eqSpHFBM2a} has an advantage over~\eqref{eqSpHFBM2b}.
\end{remark}

The convergence of the series defined by~\eqref{eqSpHFBMFiniteFull} does not depend on the order of summation; therefore, the following representation for the random process $B_\alpha^\chh(\cdot)$ is admissible:
\begin{equation}\label{eqSpHFBMFiniteVar}
  B_\alpha^\chh(t) = \sum\limits_{j = 0}^\infty \phi_j(t) \cv_j, \ \ \ t \in \mathds{T},
\end{equation}
where
\[
  \phi_j(t) = \sum\limits_{i = 0}^\infty K_{ij}^\alpha \hat P(i,t), \ \ \ j = 0,1,2,\dots
\]
Since $K^\alpha$ is an upper Hessenberg matrix, $\phi_j(\cdot)$ is a polynomial of degree $j+1$, i.e., a continuous (and infinitely smooth) function on $\mathds{T}$:
\[
  \phi_j(t) = \sum\limits_{i = 0}^{j+1} K_{ij}^\alpha \hat P(i,t).
\]

The random variables $\cv_j$ are orthonormal in the Hilbert space of random variables (see Remark~\ref{remConvergence}), i.e., $\mathrm{E} \cv_i \cv_j = \delta_{ij}$, where $\delta_{ij}$ is the Kronecker delta. Then, from the equality
\[
  B_\alpha^\chh(t) B_\alpha^\chh(\tau) = \sum\limits_{i = 0}^\infty \phi_i(t) \cv_i \sum\limits_{j = 0}^\infty \phi_j(\tau) \cv_j = \sum\limits_{i,j = 0}^\infty \phi_i(t) \phi_j(\tau) \cv_i \cv_j,
\]
we obtain the representation of the covariance function of the random process $B_\alpha^\chh(\cdot)$:
\begin{equation}\label{eqSpCovVar}
  \begin{aligned}
    R_\alpha^\chh(t,\tau) & = \mathrm{E} B_\alpha^\chh(t) B_\alpha^\chh(\tau) = \mathrm{E} \sum\limits_{i,j = 0}^\infty \phi_i(t) \phi_j(\tau) \cv_i \cv_j \\
    & = \sum\limits_{i,j = 0}^\infty \phi_i(t) \phi_j(\tau) \mathrm{E} \cv_i \cv_j = \sum\limits_{j = 0}^\infty \phi_j(t) \phi_j(\tau),
  \end{aligned}
\end{equation}
in which the series converges in $\LPTT$.

Next, a statement on the convergence of the expansion of $\mathcal{H}$-fBm in the functions $\{ \phi_j(\cdot) \}_{j=0}^\infty$ is formulated and proved. As a rule, such statements are proved for the expansion of a random process in eigenfunctions of the corresponding covariance operator (the Karhunen--Lo\`{e}ve expansion). Here, the proof scheme from~\cite{GihSco_77} is adapted to representation~\eqref{eqSpHFBMFiniteVar}.

\begin{theorem}\label{thmMain3}
The series on the right-hand side of formula~\eqref{eqSpHFBMFiniteVar} converges with probability~1 for each $t \in \mathds{T}$ and in mean square uniformly in $t$.
\end{theorem}

\begin{proof}
Note that the function $k_\alpha^\chh(t,\cdot)$ is defined for all $t \in \mathds{T}$; therefore, from the equality
\[
  k_\alpha^\chh(t,\tau) = \sum\limits_{i,j = 0}^\infty K_{ij}^\alpha \hat P(i,t) \hat P(j,\tau) = \sum\limits_{j = 0}^\infty \phi_j(t) \hat P(j,\tau)
\]
it follows that $\phi_j(t)$ are the expansion coefficients of the function $k_\alpha^\chh(t,\cdot)$ in Legendre polynomials~\eqref{eqDefLeg}.

By Parseval's identity~\cite{KolFom_76}, we have
\[
  \sum\limits_{j = 0}^\infty \phi_j^2(t) = \int_\mathds{T} \bigl( k_\alpha^\chh(t,\theta) \bigr)^2 d\theta = t,
\]
since
\[
  R_\alpha^\chh(t,\tau) = \int_\mathds{T} k_\alpha^\chh(t,\theta) k_\alpha^\chh(\tau,\theta) d\theta \ \ \ \text{and} \ \ \
  R_\alpha^\chh(t,t) = \int_\mathds{T} \bigl( k_\alpha^\chh(t,\theta) \bigr)^2 d\theta \ \ \ \bigl( k_\alpha^\chh(t,\cdot) \in \LPT \bigr).
\]

Thus,
\begin{align*}
  & \sum\limits_{j = 0}^\infty \mathrm{E} \phi_j(t) \cv_j = \sum\limits_{j = 0}^\infty \phi_j(t) \mathrm{E} \cv_j = 0, \\
  & \sum\limits_{j = 0}^\infty \mathrm{E} \bigl( \phi_j(t) \cv_j \bigr)^2 = \sum\limits_{j = 0}^\infty \phi_j^2(t) \mathrm{E} \cv_j^2 = \sum\limits_{j = 0}^\infty \phi_j^2(t) = t,
\end{align*}
hence the series on the right-hand side of formula~\eqref{eqSpHFBMFiniteVar} converges with probability~1 for each $t \in \mathds{T}$ by Kolmogorov's two-series theorem~\cite{Shi_19}.

Furthermore,
\[
  \mathrm{E} B_\alpha^\chh(t) \cv_j = \mathrm{E} \sum\limits_{i = 0}^\infty \phi_i(t) \cv_i \cv_j = \sum\limits_{i = 0}^\infty \phi_i(t) \mathrm{E} \cv_i \cv_j = \phi_j(t);
\]
therefore,
\begin{align*}
  \mathrm{E} \biggl( B_\alpha^\chh(t) - \sum\limits_{j = 0}^n \phi_j(t) \cv_j \biggr)^2 & = \mathrm{E} \bigl( B_\alpha^\chh(t) \bigr)^2 - 2 \sum\limits_{j = 0}^n \phi_j(t) \mathrm{E} B_\alpha^\chh(t) \cv_j + \sum\limits_{j = 0}^n \phi_j^2(t) \mathrm{E} \cv_j^2 \\
  & = R_\alpha^\chh(t,t) - \sum\limits_{j = 0}^n \phi_j^2(t).
\end{align*}

The function $R_\alpha^\chh(t,t) = t$ is continuous on $\mathds{T}$; therefore, the sum on the right-hand side of the last equality converges uniformly in $t$ to $R_\alpha^\chh(t,t)$ as $n \to \infty$ by Dini's theorem~\cite{Zor_16}. The theorem is proved.
\end{proof}

\begin{corollary}\label{corMain3}
The series on the right-hand side of formula~\eqref{eqSpHFBMFiniteVar} converges to $B_\alpha^\chh(\cdot)$ with probability~1 uniformly in~$t$.
\end{corollary}

\begin{proof}
Since the functions $\phi_j(\cdot)$ are continuous on $\mathds{T}$ and the random variables $\cv_j$, $j = 0,1,2,\dots$, are independent and have a standard normal distribution, the products $\phi_j(\cdot) \cv_j$ form a sequence of independent symmetric random elements with values in the space $C(\mathds{T})$ of functions continuous on $\mathds{T}$. By Theorem~\ref{thmMain3}, the series on the right-hand side of formula~\eqref{eqSpHFBMFiniteVar} converges with probability~1 for each $t \in \mathds{T}$ and in mean square uniformly in $t$.

Uniform convergence in mean square implies that for any continuous linear functional $\cz \in C^*(\mathds{T})$ (whose general form is established by the Riesz theorem~\cite{KolFom_76}), the sequence of random variables
\[
  \cz \biggl( \, \sum\limits_{j = 0}^n \phi_j(\cdot) \cv_j \biggr) = \sum\limits_{j = 0}^n \cz \bigl( \phi_j(\cdot) \bigr) \cv_j
\]
converges in mean square and, consequently, in distribution to $\cz B_\alpha^\chh(\cdot)$, since $B_\alpha^\chh(\cdot) \in C(\mathds{T})$~\cite{BegGreMis_Ber26}.

Thus, by the It\^{o}--Nisio theorem~\cite{ItoNis_OJM68}, the series on the right-hand side of formula~\eqref{eqSpHFBMFiniteVar} converges to $B_\alpha^\chh(\cdot)$ with probability~1 uniformly in $t$.
\end{proof}

\begin{remark}\label{remHFBM3}
Here, we describe the structure of the matrix of expansion coefficients of the covariance function in Legendre polynomials (the matrix representation of the covariance operator) for the two special cases considered in Remark~\ref{remHFBM1}. Denote this matrix by $S^\alpha$; then its entries are defined as follows:
\[
  S_{ij}^\alpha = \int_{\mathds{T}^2} \hat P(i,t) \hat P(j,\tau) R_\alpha^\chh(t,\tau) dt d\tau, \ \ \ i,j = 0,1,2,\dots
\]

The matrices $S^\alpha$ and $K^\alpha$ are related by~\cite{SolSemPeshNed_79}
\[
  S^\alpha = K^\alpha (K^\alpha)^\trans,
\]
and for any $\alpha > 0$, the matrix $S^\alpha$ is symmetric, since $R_\alpha^\chh(t,\tau) = R_\alpha^\chh(\tau,t)$.

If $\alpha = 1$, then $K^\alpha$ is a tridiagonal matrix. Consequently, $S^\alpha$ is a pentadiagonal matrix; moreover, all entries of the first superdiagonal and the first subdiagonal of the matrix $S^\alpha$, except $S_{01}^\alpha$ and $S_{10}^\alpha$, are zero, since all diagonal entries of the matrix $K^\alpha$ except $K_{00}^\alpha$ are zero.

If $\alpha = 3$, then $K^\alpha$ is an almost symmetric tridiagonal matrix. Consequently, $S^\alpha$ is an almost pentadiagonal matrix (the entries in the row with index $i = 0$ and the column with index $j = 0$ are, in general, nonzero).

In addition, we compare the obtained results with classical fBm $B_H(\cdot)$, which corresponds to the kernel~\cite{BiaHuOksZha_08}
\[
  k_H(t,\tau) = a_H (t-\tau)^{H-1/2} \, {}_2F_1 \biggl( \frac{1}{2} - H, H - \frac{1}{2}, H + \frac{1}{2}, 1 - \frac{t}{\tau} \biggr) 1(t-\tau),
\]
where $H \in (0,1)$ is the Hurst index, $a_H = \sqrt{2H \Gamma(H+1/2) \, \Gamma(3/2-H) / \Gamma(2-2H)}$, and ${}_2F_1(\cdot)$ is the hypergeometric function.

The function $k_H(\cdot)$ is not elementary, and the computation of its expansion coefficients in Legendre polynomials is more laborious~\cite{Ryb_MCAP25}. The matrix formed by such expansion coefficients is dense (except for the case $H = 1/2$, corresponding to standard Bm), and a representation similar to~\eqref{eqSpHFBMFiniteVar} contains, in general, non-elementary functions $\phi_j(\cdot)$ rather than polynomials.

However, the covariance function of classical fBm is an elementary function:
\[
  R_H(t,\tau) = \frac{t^{2H} + \tau^{2H} - |t-\tau|^{2H}}{2}, \ \ \ t,\tau \geqslant 0.
\]
Explicit formulae for its expansion coefficients have been obtained~\cite{Ryb_Comp25}, whereas the covariance function of $\mathcal{H}$-fBm is not elementary.
\end{remark}

\section{Approximate Representation of Hadamard Fractional Brownian Motion}\label{secSpHFBM}

The approximate representation of $\mathcal{H}$-fBm is obtained by replacing the series in~\eqref{eqSpHFBMFinite} and~\eqref{eqSpHFBMCoef} (or~\eqref{eqSpHFBMCoefFinite}) with their partial sums:
\begin{equation}\label{eqSpHFBMFiniteApprox}
  B_\alpha^\chh(t) \approx \tilde B_\alpha^\chh(t) = \sum\limits_{i = 0}^{L-1} \tilde \cb_i^\alpha \hat P(i,t), \ \ \ t \in \mathds{T},
\end{equation}
where
\[
  \tilde \cb_i^\alpha = \sum\limits_{j = 0}^{L-1} K_{ij}^\alpha \cv_j = \sum\limits_{j = \max\{0,i-1\}}^{L-1} K_{ij}^\alpha \cv_j, \ \ \ i = 0,1,\dots,L-1.
\]

If matrix notation is used, then $\tilde \cb^\alpha = \bar K^\alpha \bar \cv$, where $\tilde \cb^\alpha$ and $\bar \cv$ are random column matrices of size $L$ with entries $\tilde \cb_i^\alpha$ and $\cv_i$, respectively. The random variables $\cv_i$ are independent and have a standard normal distribution (see formula~\eqref{eqSpCV}). Furthermore, $\bar K^\alpha$ is a square matrix of size $L \times L$ with entries $K_{ij}^\alpha$.

The notation $\bar M$ corresponds to truncation of an infinite column matrix or an infinite matrix $M$, and the notation $\tilde M$ means that after truncation the remaining entries contain some error. For example,
\begin{equation}\label{eqSpHFBM2aTrunc}
  \bar K^\alpha = \bar A^\alpha \bar B,
\end{equation}
but
\begin{equation}\label{eqSpHFBM2bTrunc}
  \tilde K^\alpha = \bar A \bar B^\alpha \neq \bar K^\alpha,
\end{equation}
since the matrices $\bar K^\alpha$ and $\tilde K^\alpha$ differ in the entries of the last column. This is a consequence of the matrix structures: $\bar A$ and $\bar B$ are upper triangular matrices, while $\bar A^\alpha$ and $\bar B^\alpha$ are upper Hessenberg matrices. Thus, the use of formula~\eqref{eqSpHFBM2aTrunc}, based on~\eqref{eqSpHFBM2a}, is preferable. We also note that the number of nonzero entries (in the general case) of an upper Hessenberg matrix of size $L \times L$ is given by
\[
  \frac{L(L + 3)}{2} - 1.
\]

For the indicated approximate representation of $\mathcal{H}$-fBm, the mean-square approximation error is computed exactly. It depends on $\alpha$ and $L$:
\[
  \varepsilon = \mathrm{E} \int_\mathds{T} \bigl( B_\alpha^\chh(t) - \tilde B_\alpha^\chh(t) \bigr)^2 dt,
\]
but below this dependence is not indicated in order to simplify the notation.

\begin{theorem}\label{thmApprox}
The mean-square approximation error $\varepsilon$ is expressed by the formula
\begin{equation}\label{eqError}
  \varepsilon = \| k_\alpha^\chh(\cdot) \|_\LPTT^2 - \|\bar K^\alpha\|^2,
\end{equation}
where $\| k_\alpha^\chh(\cdot) \|_\LPTT^2$ is given by relation~\eqref{eqKalphaSquaredNorm}, and $\|\cdot\|$ denotes the Frobenius norm.
\end{theorem}

The proof uses only the fact that the function $k_\alpha^\chh(\cdot)$ belongs to $\LPTT$. It is similar to the proof of the theorem on the mean-square approximation error for classical fBm~\cite{Ryb_MCAP25} and follows from Parseval's identity.

\begin{figure}[ht]
  \centering
  \includegraphics[scale = 0.8]{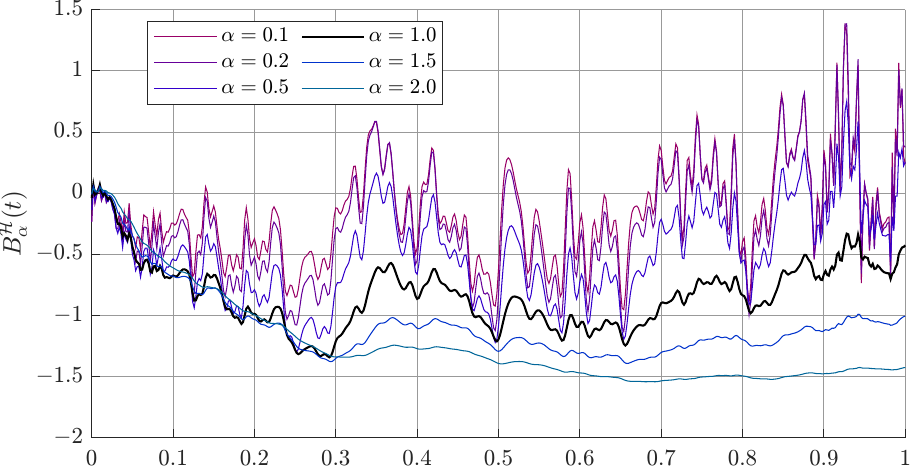}
  \vskip -1ex
  \caption{Sample paths of $B_\alpha^\chh(\cdot)$ for different $\alpha$.}\label{figPaths}
\end{figure}

Below, numerical results and plots are presented. Figure~\ref{figPaths} shows sample paths of $\mathcal{H}$-fBm $B_\alpha^\chh(\cdot)$ for $T = 1$, $\alpha = 0.1,0.2,0.5,1.0,1.5,2.0$, and $L = 256$, simulated by~\eqref{eqSpHFBMFiniteApprox}. All sample paths correspond to the same realization of the random column matrix $\bar \cv$.

The matrix $\bar K^\alpha$ obtained above allows one to approximate the function $k_\alpha^\chh(\cdot)$:
\[
  k_\alpha^\chh(t,\tau) \approx \sum\limits_{i,j = 0}^{L-1} K_{ij}^\alpha \hat P(i,t) \hat P(j,\tau),
\]
and the function $R_\alpha^\chh(\cdot)$ is approximated similarly:
\[
  R_\alpha^\chh(t,\tau) \approx \sum\limits_{i,j = 0}^{L-1} \tilde S_{ij}^\alpha \hat P(i,t) \hat P(j,\tau),
\]
where $\tilde S_{ij}^\alpha$ are the entries of the matrix $\tilde S^\alpha = \bar K^\alpha (\bar K^\alpha)^\trans$ (see Remark~\ref{remHFBM3}).

\begin{figure}[ht]
  \centering
  \includegraphics[scale = 0.7]{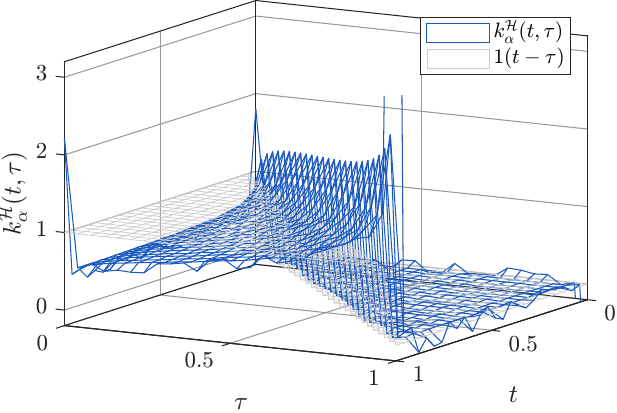} \ \ \ \includegraphics[scale = 0.7]{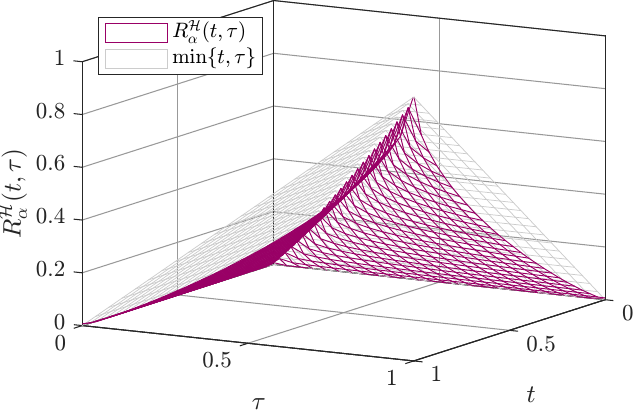}
  \vskip -1ex
  \caption{Plots of the functions $k_\alpha^\chh(\cdot)$ and $R_\alpha^\chh(\cdot)$ for $\alpha = 0.5$.}\label{figKerCov05}
  \vskip 3ex
  \centering
  \includegraphics[scale = 0.7]{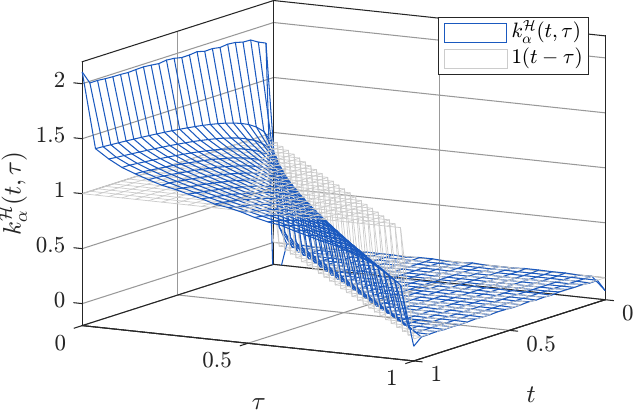} \ \ \ \includegraphics[scale = 0.7]{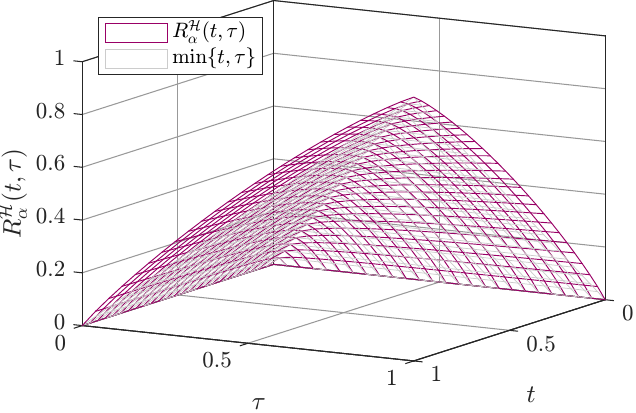}
  \vskip -1ex
  \caption{Plots of the functions $k_\alpha^\chh(\cdot)$ and $R_\alpha^\chh(\cdot)$ for $\alpha = 1.5$.}\label{figKerCov15}
\end{figure}

Plots of the functions $k_\alpha^\chh(\cdot)$ and $R_\alpha^\chh(\cdot)$ for $\alpha = 0.5$ are shown in Figure~\ref{figKerCov05}, and plots of these functions for $\alpha = 1.5$ are shown in Figure~\ref{figKerCov15}. In both cases $L = 256$; in addition, for comparison, plots corresponding to $\alpha = 1.0$, i.e., standard Bm, are given. In Figure~\ref{figKerCov05}, the approximation errors of the function $k_\alpha^\chh(\cdot)$ at the boundary of the square $\mathds{T}^2$, which are characteristic of approximations by Legendre polynomials, are clearly visible.

The mean-square approximation errors $\varepsilon$ computed by~\eqref{eqError}, rounded to $10^{-6}$, are given in Table~\ref{tabError} for $T = 1$, $\alpha = 0.1,0.2,\dots,2.0$, and $L = 4,8,\dots,1024$. Zero values in the lower right corner of the table mean that $\varepsilon < 5 \cdot 10^{-7}$.

\begin{table}[ht]
\centering
\renewcommand{\arraystretch}{1.1}
\caption{Mean-square approximation error $\varepsilon$, $\alpha \in (0,2]$.}\label{tabError}
\smartsmall
\vskip -1ex
\begin{tabular}{cccccccccc}
  \hline
  $\alpha$ & $L = 4$ & $L = 8$ & $L = 16$ & $L = 32$ & $L = 64$ & $L = 128$ & $L = 256$ & $L = 512$ & $L = 1024$ \\
  \hline
  0.1 & 0.366610 & 0.340295 & 0.316696 & 0.295110 & 0.275170 & 0.256660 & 0.239434 & 0.223382 & 0.208414 \\
  0.2 & 0.272519 & 0.234589 & 0.203110 & 0.176339 & 0.153305 & 0.133370 & 0.116067 & 0.101025 & 0.087940 \\
  0.3 & 0.205028 & 0.163559 & 0.131709 & 0.106528 & 0.086345 & 0.070061 & 0.056877 & 0.046187 & 0.037510 \\
  0.4 & 0.155898 & 0.115198 & 0.086262 & 0.064992 & 0.049112 & 0.037166 & 0.028146 & 0.021323 & 0.016157 \\
  0.5 & 0.119664 & 0.081884 & 0.057011 & 0.040009 & 0.028185 & 0.019893 & 0.014054 & 0.009933 & 0.007022 \\
  0.6 & 0.092630 & 0.058695 & 0.037994 & 0.024836 & 0.016311 & 0.010737 & 0.007075 & 0.004665 & 0.003077 \\
  0.7 & 0.072251 & 0.042401 & 0.025518 & 0.015537 & 0.009512 & 0.005840 & 0.003590 & 0.002208 & 0.001359 \\
  0.8 & 0.056752 & 0.030852 & 0.017264 & 0.009790 & 0.005588 & 0.003199 & 0.001835 & 0.001053 & 0.000605 \\
  0.9 & 0.044873 & 0.022602 & 0.011761 & 0.006212 & 0.003306 & 0.001765 & 0.000944 & 0.000506 & 0.000271 \\
  1.0 & 0.035714 & 0.016667 & 0.008065 & 0.003968 & 0.001969 & 0.000980 & 0.000489 & 0.000244 & 0.000122 \\
  1.1 & 0.028623 & 0.012370 & 0.005566 & 0.002551 & 0.001180 & 0.000548 & 0.000255 & 0.000119 & 0.000055 \\
  1.2 & 0.023125 & 0.009243 & 0.003866 & 0.001650 & 0.000712 & 0.000308 & 0.000134 & 0.000058 & 0.000025 \\
  1.3 & 0.018873 & 0.006960 & 0.002703 & 0.001075 & 0.000432 & 0.000174 & 0.000071 & 0.000029 & 0.000012 \\
  1.4 & 0.015612 & 0.005292 & 0.001905 & 0.000705 & 0.000264 & 0.000099 & 0.000038 & 0.000014 & 0.000005 \\
  1.5 & 0.013156 & 0.004078 & 0.001357 & 0.000466 & 0.000162 & 0.000057 & 0.000020 & 0.000007 & 0.000003 \\
  1.6 & 0.011370 & 0.003206 & 0.000982 & 0.000312 & 0.000101 & 0.000033 & 0.000011 & 0.000004 & 0.000001 \\
  1.7 & 0.010155 & 0.002597 & 0.000728 & 0.000213 & 0.000064 & 0.000019 & 0.000006 & 0.000002 & 0.000001 \\
  1.8 & 0.009441 & 0.002194 & 0.000562 & 0.000151 & 0.000042 & 0.000012 & 0.000003 & 0.000001 & 0.000000 \\
  1.9 & 0.009182 & 0.001962 & 0.000461 & 0.000114 & 0.000029 & 0.000007 & 0.000002 & 0.000001 & 0.000000 \\
  2.0 & 0.009343 & 0.001874 & 0.000409 & 0.000094 & 0.000022 & 0.000005 & 0.000001 & 0.000000 & 0.000000 \\
  \hline
\end{tabular}
\end{table}

If $T \neq 1$, then the errors from the above table should be multiplied by the scaling factor $T^2$, since it is contained in all terms of $\varepsilon$: $\| k_\alpha^\chh(\cdot) \|_\LPTT^2$ and $\|\bar K^\alpha\|^2$. This is a consequence of the self-similarity of $\mathcal{H}$-fBm (with Hurst index $H = 1/2$).

Using higher-precision values, the following empirical estimate was obtained: $\varepsilon \approx C/L^\gamma$ with convergence rate $\gamma \approx \alpha$, where $C > 0$ does not depend on $L$. The corresponding data are given in Table~\ref{tabOrder}, in which $\gamma = \log_2(\varepsilon_{L = 512} / \varepsilon_{L = 1024})$, and $\varepsilon_{L = 512}$ and $\varepsilon_{L = 1024}$ are the errors corresponding to truncation orders $L = 512$ and $L = 1024$.

\begin{table}[ht]
\centering
\renewcommand{\arraystretch}{1.1}
\caption{Convergence rate $\gamma$, $\alpha \in (0,2]$.}\label{tabOrder}
\smartsmall
\vskip -1ex
\begin{tabular}{lccccc}
  \hline
  $\alpha$ & 0.1 & 0.2 & 0.3 & 0.4 & 0.5 \\
  $\gamma$ & 0.100058 & 0.200121 & 0.300188 & 0.400259 & 0.500332 \\
  \hline
  \\[-1.5ex]
  \hline
  $\alpha$ & 0.6 & 0.7 & 0.8 & 0.9 & 1.0 \\
  $\gamma$ & 0.600407 & 0.700483 & 0.800559 & 0.900633 & 1.000705 \\
  \hline
  \\[-1.5ex]
  \hline
  $\alpha$ & 1.1 & 1.2 & 1.3 & 1.4 & 1.5 \\
  $\gamma$ & 1.100774 & 1.200843 & 1.300925 & 1.401070 & 1.501430 \\
  \hline
  \\[-1.5ex]
  \hline
  $\alpha$ & 1.6 & 1.7 & 1.8 & 1.9 & 2.0 \\
  $\gamma$ & 1.602424 & 1.705050 & 1.811169 & 1.922314 & 2.032140 \\
  \hline
\end{tabular}
\end{table}

The results in Tables~\ref{tabError} and~\ref{tabOrder} indicate that the function $k_\alpha^\chh(\cdot)$ for $\alpha \in (0,2]$ belongs to the Sobolev--Slobodetskii space $W_2^s(\mathds{T}^2)$ with order $s < \alpha/2$. Indeed, the generalized smoothness of the kernel of the operator $\ck_\alpha^\chh$ depends on the behavior on the diagonal $t = \tau$, and from the relation
\[
  \log \frac{t}{\tau} = -\log \biggl( 1 - \frac{t-\tau}{t} \biggr) = \frac{t-\tau}{t} + o(t-\tau),
\]
it follows that the parameter $s$ is determined by the properties of the function
\[
  \biggl( \frac{t-\tau}{t} \biggr)^{\frac{\alpha-1}{2}} 1(t-\tau),
\]
i.e., by the power $(\alpha-1)/2$. Then, $\sup s = (\alpha-1)/2 + 1/2 = \alpha/2$, which corresponds to the convergence rate in the approximation of functions by Legendre polynomials~\cite{CanQua_MC82}.

For $\alpha \in (0,1]$, the above reasoning agrees with one of the results of~\cite{BegGreMis_Ber26}, namely, with the condition of H\"{o}lder continuity of the sample paths of the random process $B_\alpha^\chh(\cdot)$ with exponent $(\alpha/2)-$, i.e., with an exponent less than $\alpha/2$. For $\alpha > 1$, this exponent does not depend on $\alpha$ and corresponds to $\alpha = 1$. However, H\"{o}lder continuity reflects a local property of the sample paths, whereas the mean-square approximation error $\varepsilon$ is an integral characteristic. For $\alpha \in (0,2]$, there is no saturation effect for $\varepsilon$.

The results of computations by~\eqref{eqError} for $T = 1$, $\alpha = 2.0,3.0,\dots,6.0$, and $L = 4,8,\dots,1024$ are given in Table~\ref{tabErrorLargeAlpha} (zero values in the upper right corner of the table mean that $\varepsilon < 5 \cdot 10^{-7}$).

\begin{table}[ht]
\centering
\renewcommand{\arraystretch}{1.1}
\caption{Mean-square approximation error $\varepsilon$, $\alpha \in [2,6]$.}\label{tabErrorLargeAlpha}
\smartsmall
\vskip -1ex
\begin{tabular}{cccccccccc}
  \hline
  $\alpha$ & $L = 4$ & $L = 8$ & $L = 16$ & $L = 32$ & $L = 64$ & $L = 128$ & $L = 256$ & $L = 512$ & $L = 1024$ \\
  \hline
  2.0 & 0.009343 & 0.001874 & 0.000409 & 0.000094 & 0.000022 & 0.000005 & 0.000001 & 0.000000 & 0.000000 \\
  3.0 & 0.032366 & 0.007943 & 0.001969 & 0.000490 & 0.000122 & 0.000031 & 0.000008 & 0.000002 & 0.000000 \\
  4.0 & 0.093379 & 0.031320 & 0.009841 & 0.002965 & 0.000868 & 0.000249 & 0.000070 & 0.000020 & 0.000005 \\
  5.0 & 0.180217 & 0.078633 & 0.030517 & 0.010967 & 0.003732 & 0.001220 & 0.000386 & 0.000119 & 0.000036 \\
  6.0 & 0.270775 & 0.147376 & 0.069218 & 0.029325 & 0.011521 & 0.004275 & 0.001517 & 0.000519 & 0.000173 \\
  \hline
\end{tabular}
\end{table}

Using higher-precision values allows one to compute $\gamma = \log_2(\varepsilon_{L = 512} / \varepsilon_{L = 1024})$ (see Table~\ref{tabOrderLargeAlpha}).

\begin{table}[ht]
\centering
\renewcommand{\arraystretch}{1.1}
\caption{Convergence rate $\gamma$, $\alpha \in [2,6]$.}\label{tabOrderLargeAlpha}
\smartsmall
\vskip -1ex
\begin{tabular}{lccccc}
  \hline
  $\alpha$ & 2.0 & 3.0 & 4.0 & 5.0 & 6.0 \\
  $\gamma$ & 2.032140 & 2.000176 & 1.860361 & 1.723243 & 1.588688 \\
  \hline
\end{tabular}
\end{table}

In this case, a saturation effect manifests itself. It is caused by the influence of the singularity of the function $k_\alpha^\chh(\cdot)$ at $\tau = 0$ (for fixed $t$). Indeed, from the relation
\[
  \log \frac{t}{\tau} =  \log t - \log \tau
\]
it follows that the smoothness of the kernel of the operator $\ck_\alpha^\chh$ is determined by the properties of the function
\[
  (-\log \tau)^{\frac{\alpha-1}{2}},
\]
which bounds the parameter $s$ from above by unity~\cite{SheTanWan_11}. Thus, $\sup s = \min\{\alpha/2,1\}$.

Summarizing the obtained data, we arrive at the following empirical result:
\[
  \varepsilon \approx C/L^\gamma, \ \ \ \lim_{L \to \infty} \gamma = \min\{\alpha,2\}.
\]
although finding the exact asymptotic formula is beyond the scope of this study.

\begin{remark}\label{remComparison}
For $\alpha \in (0,2]$, $\mathcal{H}$-fBm $B_\alpha^\chh(\cdot)$ is similar in the character of the mean-square approximation error to Liouville (or Riemann--Liouville) fBm $\check B_H(\cdot)$~\cite{ManNess_SR68}, to which corresponds the kernel of the Riemann--Liouville fractional integration operator of order $\beta = H + 1/2$~\cite{KilSriTru_06}:
\[
  \check k_H(t,\tau) = \frac{1}{\Gamma(H+1/2)} \, (t-\tau)^{H-1/2} 1(t-\tau).
\]

Its representation as a series in Legendre polynomials was studied in~\cite{Ryb_Comp25}. The cited paper does not give the mean-square approximation error for Liouville fBm; however, it is natural to expect that it obeys the same law due to the power function $(t-\tau)^{H-1/2}$, i.e., in this case $\varepsilon \approx C/L^\gamma$ with convergence rate $\gamma \approx 2H$, where $C > 0$ does not depend on $L$.

The dependence of the mean-square approximation error for classical fBm $B_H(\cdot)$ on the Hurst index $H$ is more complicated: as $H \to 0$ or $H \to 1$, the convergence rate tends to zero, and its maximum is attained at a value of $H$ close to $0.7$~\cite{Ryb_MCAP25}. Moreover, the sample paths of the random process $B_H(\cdot)$ are H\"{o}lder continuous with exponent $H-$~\cite{BiaHuOksZha_08, Mis_08}.
\end{remark}

For the approximate representation of the covariance function of the random process $B_\alpha^\chh(\cdot)$, we can take formula~\eqref{eqSpCovVar} as a basis. Then
\[
  R_\alpha^\chh(t,\tau) \approx \tilde R_\alpha^\chh(t,\tau) = \sum\limits_{j = 0}^n \phi_j(t) \phi_j(\tau) \ \ \ \text{and} \ \ \ \tilde R_\alpha^\chh(t,t) = \sum\limits_{j = 0}^n \phi_j^2(t).
\]

The approximation error of the variance for all $t \in \mathds{T}$ is expressed as follows (the dependence on $\alpha$ and $n$ is also not indicated in order to simplify the notation):
\[
  \epsilon(t,t) = \bigl| R_\alpha^\chh(t,t) - \tilde R_\alpha^\chh(t,t) \bigr| = R_\alpha^\chh(t,t) - \sum\limits_{j = 0}^n \phi_j^2(t) = t - \sum\limits_{j = 0}^n \phi_j^2(t) \geqslant 0,
\]
and it can be computed exactly.

By the Cauchy--Bunyakovsky--Schwarz inequality~\cite{KolFom_76}, for all $t,\tau \in \mathds{T}$ we have
\begin{align*}
  \epsilon(t,\tau) & = \bigl| R_\alpha^\chh(t,\tau) - \tilde R_\alpha^\chh(t,\tau) \bigr| = \biggl| R_\alpha^\chh(t,\tau) - \sum\limits_{j = 0}^n \phi_j(t) \phi_j(\tau) \biggr| = \biggl| \sum\limits_{j = n+1}^\infty \phi_j(t) \phi_j(\tau) \biggr| \\
  & \leqslant \biggl( \, \sum\limits_{j = n+1}^\infty \phi_j^2(t) \biggr)^{1/2} \biggl( \, \sum\limits_{j = n+1}^\infty \phi_j^2(\tau) \biggr)^{1/2} = \sqrt{\epsilon(t,t) \epsilon(\tau,\tau)},
\end{align*}
since
\[
  \epsilon(t,t) = \sum\limits_{j = n+1}^\infty \phi_j^2(t).
\]

Since $\epsilon(t,t)$ converges to zero uniformly in $t$, the obtained estimate implies the uniform convergence of $\epsilon(t,\tau)$ to zero in $t$ and $\tau$ (as $n \to \infty$). Moreover, if $n = L-1$, then the relation
\[
  \varepsilon \approx \int_\mathds{T} \epsilon(t,t) dt
\]
holds, where the inaccuracy is due to the fact that from the matrix $\bar K^\alpha$ (the truncated matrix $K^\alpha$) we can exactly find only the functions $\phi_j(\cdot)$ for $j = 0,1,\dots,n-1$, while $\phi_n(\cdot)$ is determined approximately. The last formula is based on the fact that $\|\bar K^\alpha\|^2 = \tr[\bar K^\alpha (\bar K^\alpha)^\trans] = \tr \tilde S^\alpha$, and the trace of the matrix of expansion coefficients of the covariance function defined on $\mathds{T}^2$ is equal to its integral along the diagonal $t = \tau$ (the covariance operator is a trace class operator).

For example, $\max_{t \in \mathds{T}} \epsilon(t,t) \approx 1.92 \cdot 10^{-2}$ for $\alpha = 0.5$ and $\max_{t \in \mathds{T}} \epsilon(t,t) \approx 2.77 \cdot 10^{-5}$ for $\alpha = 1.5$ ($T = 1$, $n = 255$). If $T \neq 1$, then these estimates should be multiplied by the scaling factor $T$.

\begin{remark}\label{remProgram}
The use of Legendre polynomials as a basis involves a certain difficulty in implementing algorithms for computing the entries of the matrix $K^\alpha$. The reason is the imbalance in orders of the entries of the matrices $A^\alpha$ and $B$, which leads to significant rounding errors in floating-point computations with single or double precision (the recommended restriction is $L \leqslant 20$). This problem can be solved by using floating-point computations with arbitrary precision or by using symbolic computations. The recommended precision (number of decimal digits) is given by
\[
  N = \biggl\lceil \frac{25}{32} \, L \biggr\rceil,
\]
where $\lceil \,\cdot\, \rceil$ denotes rounding up to the nearest integer.

Table~\ref{tabAccuracy} contains the values of $N$ depending on $L$. The numerical results in this paper were obtained with exactly this choice of precision.

Note that the structure of the matrices $\bar A^\alpha$ and $\bar B$ (an upper Hessenberg matrix and an upper triangular matrix) allows one to store their entries in a single matrix of size $(L+2) \times L$ or $L \times (L+2)$ to save memory in a software implementation: the total number of nonzero entries (in the general case) is
\[
  \frac{L(L + 3)}{2} - 1 + \frac{L(L + 1)}{2} = L(L + 2) - 1.
\]
For example,
\[
  \left( \begin{array}{ccc}
    \tm{*} & \tm{*} & \tm{*} \\
    \tm{*} & \tm{*} & \tm{*} \\
    0 & \tm{*} & \tm{*}
  \end{array} \right),
  \left( \begin{array}{ccc}
    \tb{*} & \tb{*} & \tb{*} \\
    0 & \tb{*} & \tb{*} \\
    0 & 0 & \tb{*}
  \end{array} \right) \mapsto
  \left( \begin{array}{ccccc}
    \tb{*} & \times & \tm{*} & \tm{*} & \tm{*} \\
    \tb{*} & \tb{*} & \tm{*} & \tm{*} & \tm{*} \\
    \tb{*} & \tb{*} & \tb{*} & \tm{*} & \tm{*}
  \end{array} \right).
\]
where $\times$ denotes an unused entry.
\end{remark}

\begin{table}[ht]
\centering
\renewcommand{\arraystretch}{1.1}
\caption{Recommended precision $N$ (number of decimal digits).}\label{tabAccuracy}
\setlength{\tabcolsep}{12pt}
\smartsmall
\vskip -1ex
\begin{tabular}{ccccccc}
  \hline
  $L$ & $32$ & $64$ & $128$ & $256$ & $512$ & $1024$ \\
  $N$ & $25$ & $50$ & $100$ & $200$ & $400$ & $800$ \\
  \hline
\end{tabular}
\end{table}

\section{Conclusion}\label{secSpConcl}

The main results of this study are related to the representation of $\mathcal{H}$-fBm as a series in Legendre polynomials and its application to the approximation and simulation of this random process. $\mathcal{H}$-fBm is also represented as a series in nonorthogonal polynomials (linear combinations of Legendre polynomials) with random coefficients\,---\,independent random variables having a standard normal distribution. The uniform convergence of this series in mean square and with probability~1 is proved.

The proposed method allows one to approximately simulate $\mathcal{H}$-fBm in continuous time while exactly controlling the mean-square approximation error. At the same time, consistency is preserved between the two random processes: $\mathcal{H}$-fBm and the standard Bm driving it.

The obtained results provide a basis for the spectral representation of Hadamard fractional white noise (a generalized random process, or a random linear functional), which can then naturally be used to describe and simulate stochastic integrals or solutions of linear stochastic differential equations with $\mathcal{H}$-fBm.

\end{document}